\documentclass[11pt]{amsart}
\usepackage[a4paper,margin=29mm]{geometry}
\usepackage{amssymb,tikz,url}
\newtheorem{theorem}{Theorem}
\newtheorem{lemma}[theorem]{Lemma}
\newtheorem{proposition}[theorem]{Proposition}
\DeclareMathOperator{\lk}{lk}

\newcommand{\K}{K_{4,4}}
\title{A knotless graph with no primitive embedding}
\author{Makoto Ozawa}
\address{Department of Natural Sciences, Faculty of Arts and Sciences,
Komazawa University, Tokyo 154-8525, Japan}
\date{}
\begin{document}
\begin{abstract}
Deleting one edge of the central hexagon of Foisy's graph gives a
counterexample to the conjecture of Ozawa and Tsutsumi that every graph
admitting a knotless embedding admits a primitive embedding.
The key observation is that in any knotless embedding of $\K$ the two
pairs of cycles with nonzero linking number partition the edge set.
We use both pairs to force a configuration detected by Nikkuni's
handcuff invariant.
\end{abstract}
\maketitle

\section{The graph and the result}
We work in the piecewise linear category in $S^3$. An embedding is
\emph{knotless} if each cycle is unknotted. It is \emph{primitive} if
contracting any spanning tree in any one component gives a trivial
bouquet for that component. Here trivial means isotopic into a sphere.
A graph is called knotless or primitive if it admits the corresponding
embedding. Ozawa and Tsutsumi asked whether these two classes coincide
\cite[Conjecture 1.2]{OT}.

Write $X,U,V,Y$ for the triples of vertices labelled $a,b,c,d$,
respectively, with subscripts in $\{1,2,3\}$. Let $G$ consist of
$L=K_{3,3}(X,U)$, $R=K_{3,3}(Y,V)$, a vertex $z$ joined to $X\cup Y$,
and the path
\[
 b_3\,c_3\,b_2\,c_2\,b_1\,c_1.
\]
Thus $F=G+b_3c_1$ is Foisy's graph. Rotations and reflections of the
central hexagon extend to automorphisms of $F$, interchanging the two
sides when necessary.

\begin{theorem}\label{main}
The graph $G$ is knotless and has no primitive embedding.
\end{theorem}
Foisy proved that $F$ is minor-minimal intrinsically knotted \cite{F}.
This gives the first assertion. For the second, we first derive a
constraint on \emph{every} knotless embedding. Only the final step
requires primitivity.

\begin{figure}[!ht]
\vspace*{-12pt}
\centering
\begin{tikzpicture}[scale=.88,every node/.style={font=\small}]
\coordinate (z) at (0,2.85);
\foreach \i in {1,2,3}{
\coordinate (a\i) at (-4,3-1.5*\i);
\coordinate (b\i) at (-1.25,3-1.5*\i);
\coordinate (c\i) at (1.25,3-1.5*\i);
\coordinate (d\i) at (4,3-1.5*\i);}
\foreach \i in {1,2,3}{
\foreach \j in {1,2,3}{
\draw[black!65] (a\i)--(b\j) (c\i)--(d\j);}
\draw (z) .. controls ({-2-\i},{1.6+1.25*\i}) and ({-3.1-1.15*\i},{3.8-1.5*\i}) .. (a\i);
\draw (z) .. controls ({2+\i},{1.6+1.25*\i}) and ({3.1+1.15*\i},{3.8-1.5*\i}) .. (d\i);}
\draw[very thick,blue!60!black] (b3)--(c3)--(b2)--(c2)--(b1)--(c1);
\foreach \i in {1,2,3}{
\foreach \x/\pos in {a/left,b/above,c/above,d/right}
\fill (\x\i) circle (2pt) node[\pos,fill=white,inner sep=1pt,yshift=1pt] {$\x_{\i}$};}
\fill (z) circle (2pt) node[above] {$z$};
\end{tikzpicture}
\caption{The abstract graph $G$. Only marked points are vertices.
The heavy path is the central hexagon with $b_3c_1$ removed.}
\end{figure}
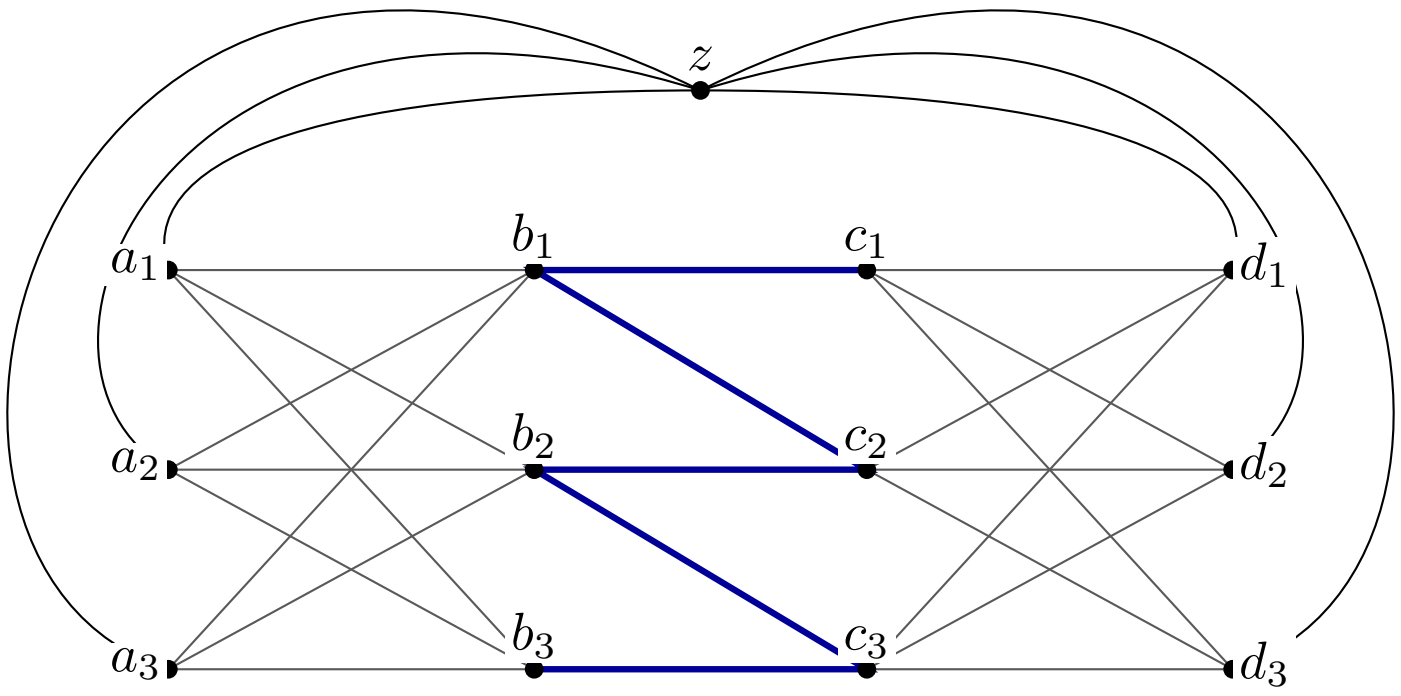

\section{Two complementary pairs}
A pair will always mean an unordered pair of vertex-disjoint cycles.
Call a pair \emph{active} if its linking number is nonzero. We suppress
the embedding in the notation. Every cycle of a spatial minor lifts to a cycle
of the original graph with the same knot type. Thus knotlessness passes to
spatial minors.
In a tree contraction, a cycle through the contracted vertex lifts
using the unique path in the tree between its two attachment points.
For a disjoint pair at most one cycle uses this vertex. Its lifted link
has the same link type, as is seen by shrinking a regular neighborhood
of the tree.

\begin{lemma}\label{partition}
In any knotless embedding of $\K$ there are exactly two active pairs.
Each has absolute linking number one. Their edge sets are complementary.
In particular, changing the embedding of one edge while keeping the
embedding knotless preserves the set of active pairs.
\end{lemma}
\begin{proof}
For each edge $h$, $\K-h$ belongs to the Petersen family.
The parity theorem for this family and O'Donnol's theorem
\cite[Theorem 2]{O} give exactly one active pair in $\K-h$, with
absolute linking number one. Equivalently, this follows by setting all
second Conway coefficients equal to zero in \cite[Theorem 1.2]{HN}.
Every pair in $\K$ consists of two squares and avoids eight edges.
Counting incidences between edges and active pairs avoiding them gives
$16=8N$, where $N$ is the number of active pairs. Each edge thus occurs
in exactly one of the two pairs. The pair avoiding a changed edge is
fixed, and the complementary eight edges determine the other pair.
\end{proof}

Let $A_{\alpha i}=L-\{a_\alpha,b_i\}$ and
$B_{\beta j}=R-\{d_\beta,c_j\}$. Put
$L^+=K_{3,4}(X,U\cup\{z\})$ and $R^+=K_{3,4}(Y,V\cup\{z\})$.

\begin{lemma}\label{zero}
In any knotless embedding of $G$, every cycle of $L$ has linking
number zero with every cycle of $R^+$. The same holds with left and
right interchanged.
\end{lemma}
\begin{proof}
Fix distinct $p,q$ and any $\ell$. Put $D=zd_pc_\ell d_qz$.
Contract the tree consisting of the three edges $d_pc_i$ and the
edge $c_\ell d_q$ to $w$. Retain $L^+$ and the three edges $b_ic_i$.
For the last edge $wz$ choose either $d_pz$ or $d_qz$, discarding
all unused edges and vertices. Both choices give $\K$ with parts
$X\cup\{w\}$ and $U\cup\{z\}$. Use the same shrinking of the same
tree in both constructions, so the embeddings agree off $wz$.

The nine pairs using $wz$ are $(A_{\alpha i},za_\alpha b_iwz)$.
By Lemma~\ref{partition} the same one of them is active in both
embeddings. For each pair orient the two lifts of its second cycle
consistently along $za_\alpha b_i$. Their difference as integral
chains is $\pm D$: the common tree path cancels, leaving the path
$d_pc_\ell d_q$ and the two edges to $z$. This also holds for $i=\ell$.
Consequently $\lk(A_{\alpha i},D)$ can be nonzero for at most one
index pair. For fixed $\alpha$, the three squares of the theta graph
$L-a_\alpha$ can be oriented so that their sum is zero. Taking linking
numbers with $D$ rules out a single nonzero entry.

The squares through $z$ generate the integral cycle group of $R^+$:
take the spanning tree consisting of all $zd_p$ and all $d_1c_i$.
Its fundamental cycles are such squares. The squares of $L$ likewise
generate its cycle group, by taking the two stars at the ends of any
edge. Bilinearity gives the assertion. The involution exchanging
$a_i$ with $d_i$ and $b_i$ with $c_{4-i}$ fixes $z$ and proves the
other assertion.
\end{proof}

\section{Forcing four cycles}
\begin{proposition}\label{force}
Every knotless embedding of $G$ contains four cycles $C_1,\ldots,C_4$
such that successive cycles meet in a single vertex or a single edge,
nonsuccessive cycles are disjoint, and
\[
 \lk(C_1,C_4)=0,\qquad
 |\lk(C_1,C_3)|=|\lk(C_2,C_4)|=1 .
\]
\end{proposition}
\begin{proof}
Contract the star at $d_1$ with leaves $c_1,c_2,c_3$ to $w$, using
$zd_1$ and the edges $b_ic_i$ as before. The active pair using $wz$
determines indices $\alpha,i$. For any central edge $b_ic_k$,
\begin{equation}\label{left}
 |\lk(A_{\alpha i},za_\alpha b_ic_kd_qz)|=1
 \quad\text{for every }q.
\end{equation}
First take $q=1$. Replacing $b_ic_i$ by $b_ic_k$ changes only $b_iw$ in the
minor, so Lemma~\ref{partition} applies. Varying $q$ changes the
lift by a cycle in $R^+$, so Lemma~\ref{zero} applies. By symmetry
there are $\beta,j$ such that for every central edge $b_\ell c_j$,
\begin{equation}\label{right}
 |\lk(B_{\beta j},zd_\beta c_jb_\ell a_pz)|=1
 \quad\text{for every }p.
\end{equation}

\emph{Ordinary case.} Unless $(i,j)=(1,1)$ or $(3,3)$, the central
path provides edges $b_ic_k,b_\ell c_j$ with $k\ne j$ and $\ell\ne i$.
Indeed, failure requires a leaf of the path paired with its sole
neighbor. Choose $p\ne\alpha$, $q\ne\beta$ and take
\[
 C_1=A_{\alpha i},\quad C_2=zd_\beta c_jb_\ell a_pz,\quad
 C_3=za_\alpha b_ic_kd_qz,\quad C_4=B_{\beta j}.
\]
The successive intersections are $b_\ell a_p$, $\{z\}$ and $c_kd_q$.
All other intersections are empty. The linking numbers follow from
\eqref{left}, \eqref{right} and Lemma~\ref{zero}.

\emph{Exceptional case.} By the involution in Lemma~\ref{zero} it
suffices to consider $i=j=3$. Write
$\{\alpha,r,s\}=\{1,2,3\}$. The complement of the active pair
$(A_{\alpha3},za_\alpha b_3wz)$ in the left minor consists of
\[
 Q=za_rb_3a_sz,\qquad a_\alpha b_1wb_2a_\alpha.
\]
Change just the attachment $b_1c_1$ to $b_1c_2$, keeping $b_2c_2$.
By Lemma~\ref{partition}, both pairs remain active. The two edges
at $w$ in the second cycle now attach at $c_2$, so its lift uses
no tree edge. Thus
\begin{equation}\label{exception}
 |\lk(Q,a_\alpha b_1c_2b_2a_\alpha)|=1 .
\end{equation}
Now take
\[
 C_1=Q,\quad C_2=zd_\beta c_3b_2a_rz,\quad
 C_3=a_\alpha b_1c_2b_2a_\alpha,\quad C_4=B_{\beta3}.
\]
The successive intersections are $za_r$, $\{b_2\}$ and $\{c_2\}$,
with all others empty. Use \eqref{right} and \eqref{exception}.
Since $Q\subset L^+$ and $C_4\subset R$, the reversed assertion of
Lemma~\ref{zero} gives $\lk(Q,C_4)=0$.
\end{proof}

\section{The obstruction to primitivity}
An embedding is \emph{free} if its complement has free fundamental
group. By \cite[Theorems 1.1 and 1.4]{OT}, primitivity passes to
spatial minors and implies freeness for every connected subgraph.
The connectedness qualification matters for links.

\begin{lemma}\label{obstruction}
A primitive embedding cannot contain a spatial minor of Nikkuni's
$P_4$ whose end loops form the unlink and whose two opposite linking
numbers are nonzero.
\end{lemma}
\begin{proof}
The graph $P_4$ has loops $C_1,C_4$ at the ends of a path of length
two, each path edge doubled to give $C_2,C_3$ in order. Let $f$ denote the induced embedding of $P_4$. Orient the
cycles and label the edges as in \cite[Fig.~7]{N}. Choosing one
edge from each doubled pair gives four handcuffs $H_{ij}$,
$i=1,2$, $j=3,4$. The end linking number is zero, so each
$n(H_{ij})$ is defined.
By \cite[Lemma~4.3 and its proof]{N},
\[
 \xi(f)=\sum_{i=1}^{2}\sum_{j=3}^{4}(-1)^{i+j}n(H_{ij})
     =2\,\lk(C_1,C_3)\,\lk(C_2,C_4)\ne0.
\]
Some $n(H_{ij})$ is nonzero.
By \cite[Lemma 3.1]{N} this handcuff is irreducible and hence nontrivial.

Suppress the bivalent vertex of its joining path. Every proper subgraph
of the resulting handcuff is trivial: deleting the joining edge gives
the unlink, and deleting a loop leaves an unknot with a pendant edge.
The latter edge can be shrunk into a small ball at its attachment.
In particular every proper subgraph is free. By the
Scharlemann--Thompson criterion for planar graphs \cite{ST}, if the
handcuff itself were free, it would be trivial. Thus it is nonfree.
This contradicts the freeness of the connected handcuff in the
primitive minor.
\end{proof}

\newpage
\begin{proof}[Proof of Theorem~\ref{main}]
Suppose the embedding is primitive. It is knotless, so choose the
cycles of Proposition~\ref{force}. The graph $G$ is at least
$3$-connected: deleting at most two vertices leaves each copy of
$K_{3,3}$ connected and at least one of the three matching edges
$b_ic_i$ intact. If $z$ survives, so does a neighbor of $z$.
By Menger's theorem there are three vertex-disjoint paths from $C_1$
to $C_4$ with interiors off both cycles. On either cycle any
permutation of the three marked endpoints is induced by a homeomorphism
of the circle. Thus the two cycles and the paths form a subdivision
of $H_3$, irrespective of the endpoint orders. This subgraph inherits
primitivity, which also survives suppression of the bivalent vertices
by \cite[Theorem~1.4]{OT}. By \cite[Theorem~1.12(iii)]{OT} the end link is a
$(2,2m)$-torus link. Its absolute linking number is $|m|$, so it
is the unlink.

For clarity, the two possible patterns of intersection are shown below.
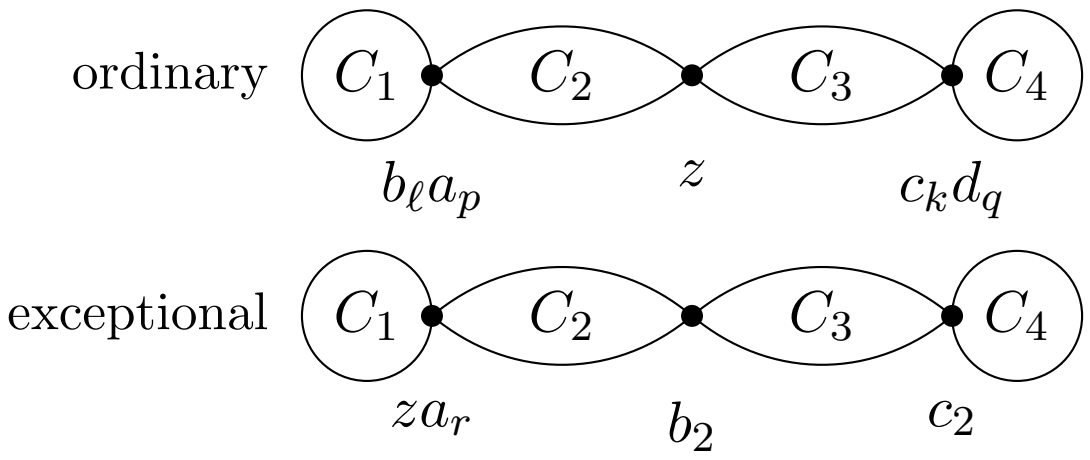
\begin{center}
\begin{tikzpicture}[scale=.86]
\foreach \h/\t in {0/ordinary,-1.85/exceptional}{
\begin{scope}[yshift=\h cm]
\node[anchor=east] at (-1.1,0) {\small \t};
\draw (-.5,0) circle (.5) (4.5,0) circle (.5);
\draw (0,0) to[bend left=40] (2,0) to[bend left=40] (4,0)
 to[bend left=40] (2,0) to[bend left=40] (0,0);
\foreach \x in {0,2,4}\fill (\x,0) circle (2.4pt);
\foreach \x/\i in {-.5/1,1/2,3/3,4.5/4}\node at (\x,0) {$C_\i$};
\end{scope}}
\node[below] at (0,-.5) {$b_\ell a_p$};
\node[below] at (2,-.5) {$z$};
\node[below] at (4,-.5) {$c_kd_q$};
\node[below] at (0,-2.35) {$za_r$};
\node[below] at (2,-2.35) {$b_2$};
\node[below] at (4,-2.35) {$c_2$};
\end{tikzpicture}

\small Labels below the vertices indicate the original intersections.
\end{center}
In the union of the four cycles contract each shared edge.
Each contracted edge meets at most one member of each nonsuccessive
pair, preserving its link type. The resulting graph is a subdivision
of $P_4$. Suppressing bivalent vertices preserves primitivity and
leaves the oriented handcuffs unchanged as embedded subsets. Hence
neither $n(H_{ij})$ nor $\xi(f)$ changes. Lemma~\ref{obstruction}
gives the contradiction.
\end{proof}


\paragraph{Disclosure.}
The author used OpenAI's ChatGPT to develop the proof and draft the
manuscript, and Anthropic's Claude to check the proof, explore
linking-number constraints through lattice computations and review
the manuscript. The proof does not rely on these computations.

\end{document}